\documentclass[12pt,leqno]{article}
\usepackage[a4paper, margin=25.4mm]{geometry}
\usepackage{amssymb}
\usepackage{amsmath}
\usepackage{amsthm}
\usepackage{stmaryrd}
\usepackage{mathtools,mathrsfs}
\usepackage[pagebackref]{hyperref}
\hypersetup{citecolor=purple, linkcolor=blue, colorlinks=true}
\usepackage{booktabs}
\usepackage{enumerate}
\usepackage{comment}
\usepackage{tikz}
\usepackage{pgfplots}
\usepackage{url}
\usepackage[T2A,T1]{fontenc}
\usepackage{authblk}  
\usepackage{graphicx} 
\pgfplotsset{compat=newest}

\newtheorem{theorem}{Theorem}[section]

\newtheorem{lemma}[theorem]{Lemma}
\newtheorem{corollary}[theorem]{Corollary}

\theoremstyle{definition}

\newtheorem{remark}[theorem]{Remark}

\renewcommand{\le}{\leqslant}
\renewcommand{\ge}{\geqslant}
\renewcommand{\leq}{\leqslant}
\renewcommand{\geq}{\geqslant}
\newcommand{\coloneq}{\vcentcolon=}      
\newcommand{\eps}{\varepsilon}
\newcommand{\cH}{{\mathcal{H}}}

\newcommand{\IFF}{\Leftrightarrow} 

\newcommand{\Z}{{\mathbb Z}}
\newcommand{\floor}[1]{{\lfloor #1\rfloor}}
\newcommand{\Floor}[1]{{\left\lfloor #1\right\rfloor}}
\newcommand{\ceil}[1]{{\lceil #1\rceil}}
\newcommand{\Ceil}[1]{{\left\lceil #1\right\rceil}}

\def\Kop{\operatornamewithlimits{%
  \mathchoice{\vcenter{\hbox{\LARGE $\mathcal{K}$}}}
             {\vcenter{\hbox{\large $\mathcal{K}$}}}
             {\mathrm{\mathcal{K}}}
             {\mathrm{\mathcal{K}}}}}

\author[1]{S.P. Glasby}
\affil[1]{\small Center for the Mathematics of Symmetry and Computation,
  University of\newline Western Australia, Perth 6009, Australia\quad
  \href{mailto:Stephen.Glasby@uwa.edu.au}{Stephen.Glasby@uwa.edu.au}}

\title{The maximizing input for a weighted\\ partial sum of binomial~coefficients}

\date{\today}

\begin{document}
\maketitle

\begin{abstract} 
  Fix a real number $\omega>1$, and let $m,r\in\mathbb{Z}$ satisfy
  $0\leq r\leq m$. The weighted partial binomial sum
  $g(r)=g_{\omega,m}(r)=\omega^{-r}\sum_{i=0}^r\binom{m}{i}$
  is known to be unimodal.  This means that $g(r)$ has a maximizing
  input $r_0=r_0(\omega,m)$ defined by
  \[
  1=g(0)<\cdots<g(r_0-1)\leq g(r_0) > \cdots>g(m)=(2/\omega)^m.
  \]
  We prove that
  $\lfloor\frac{m+2}{\omega+1}\rfloor\leq r_0(\omega,m)\leq\lceil\frac{m-k(\omega)}{\omega+1}\rceil$  
  holds for all $m\geq0$ and all $\omega>1$ where
  $k(\omega)=\lceil\omega-2-\frac{2}{\omega-1}\rceil\in\mathbb{Z}$.
  The bounds are essentially best possible for $\omega>\sqrt{3}$
  where they imply that $r_0(\omega,m)-\lfloor\frac{m+2}{\omega+1}\rfloor\in\{0,
  1\}$. Our proof employs a continued fraction
  approximation to $\binom{m}{r}/\sum_{i=0}^r\binom{m}{i}$ for $\omega>3$,
  and an entirely different approximation for $1<\omega\le3$. These
  approximations, together with Stirling's bounds, should find applications
  whenever partial sums of binomial coefficients~arise.
  
\end{abstract} 


\section{Introduction}

Partial sums of binomial coefficients arise in combinatorics, discrete
mathematics, probability, information theory, coding theory and elsewhere.
They have
a wide variety of applications including determining probabilities, analyzing
algorithms, evaluating power series, and constructing closed-form solutions.
We use the following notation\footnote{We use $m,r$ rather than $n,k$ because of connections with Reed-Muller codes ${\rm RM}(r,m)$, see~\cite{GP1}.}:
\begin{equation}\label{E1}
  s_m(r)\coloneq\sum_{i=0}^r\binom{m}{i}
  \qquad\textup{where $m,r\in\Z$ and $0\le r\le m$.}
\end{equation}

Since $s_m(r)+s_m(m-r-1)=2^m$, it is common to assume
$0\le r\le\floor{\frac{m}{2}}$.
The sum $s_m(r)$ is dominated by its last summand $\binom{m}{r}$ if
$r\le\frac{m}{2}$, so it is natural to consider the ratio $\binom{m}{r}/s_m(r)$.
The reciprocal ratio $s_m(r)/\binom{m}{r}$ equals a finite hypergeometric series
$F(1, -r;m- r+ 1; -1)$, see~\cite[(5.100), p.\,217]{GKP}.
Since there is no known closed form for $s_m(r)$ unless
$r$ is close to $0, \frac{m}{2}, m$, it is important to find sharp
approximations to the ratio $\binom{m}{r}/s_m(r)$. The form of the desired
approximation depends on the particular application. We need upper
and lower bounds and not \emph{asymptotic}
approximations such as~\cite[Lemma~3.3]{Worsch}. A sharp (and easy)
lower bound is $\frac{m-2r+1}{m-r+1}\le\frac{\binom{m}{r}}{s_m(r)}$
for $r\le\floor{\frac{m}{2}}$.

A sequence of progressively sharper upper and lower bounds for
$\binom{m}{r}/s_m(r)$ can be obtained from a remarkable continued fraction
expansion. Let $a_i=m-2r+3i$ and $b_i=2i(r+1-i)$ for $0\le i\le r$.
If $r\in\{0,1,\dots,m\}$, then by~\cite[Theorem~1.1(a)]{GP2},
\begin{equation}\label{E:Kop}
  (m-r)\frac{\binom{m}{r}}{s_m(r)}=a_0+\cH_r
  \qquad\textup{where}\qquad \cH_r\coloneq\Kop_{i=1}^{r} \frac{b_i}{a_i}=
  \cfrac{b_1}{a_1 +\cfrac{b_2}{a_2 +\cfrac{b_3}{\llap{\ensuremath{\ddots}} \raisebox{-0.8em}{\ensuremath{a_{r-1} + \cfrac{b_r}{a_r}}}}}}.
\end{equation}
Here $\Kop$ is for `Kettenbruch', German
for `continued fraction'. It is hard to compare the $j$th `head',
$\cH_j=\Kop_{i=1}^{j} \frac{b_i}{a_i}$, to $\cH_r=\Kop_{i=1}^{r} \frac{b_i}{a_i}$
if some of the $a_i$ are negative. However, if $r\le\floor{m/2}+1$,
then $a_1,\dots, a_r$ are positive (and $b_i>0$), and~\cite[Proposition~2.3]{GP2} gives
\begin{equation}\label{E:H}
  0=\cH_0<\cH_2<\cdots<\cH_r<\cdots<\cH_3<\cH_1=\frac{b_1}{a_1}.
\end{equation}
This leads to sharp bounds for $\binom{m}{r}/s_m(r)$ via~\eqref{E:Kop}.
These bounds play an important role in~\cite{GP2}
and this paper, and may find further applications elsewhere. 

Fix a real number $\omega>1$. Given integers $m,r$ satisfying $0\le r\le m$, set
\begin{equation}\label{E2}
  g_{\omega,m}(r)\coloneq\omega^{-r}\sum_{i=0}^r\binom{m}{i}\qquad\textup{and}\qquad
  h_m(r)\coloneq\frac{\binom{m}{r}}{s_m(r-1)}\quad\textup{where $r\ne0$.}
\end{equation}
It is easy to see (e.g., see Lemma~\ref{L:r0}(a)) that
$h_m(r)$ is a strictly decreasing function of~$r$ and
$s_m(r)/\binom{m}{r}=1+1/h_m(r)$ is increasing.
Consequently $g_{\omega,m}(r)$
is \emph{strictly unimodal}. Hence the sequence
$(g_{\omega,m}(r))_{r=0}^m$ has a maximizing
input $r_0=r_0(\omega,m)$ defined~by:
\begin{equation}\label{D:r0}
  g_{\omega,m}(0)<\cdots<g_{\omega,m}(r_0-1)\le g_{\omega,m}(r_0)
    > \cdots>g_{\omega,m}(m).
\end{equation}

The lower bound $\floor{\frac{m+2}{\omega+1}}\le r_0$
is proved in~\cite[Proposition~2.3]{GP2}, see also Lemma~\ref{L:r0}(e).
It holds for any $\omega>1$. The goal of this paper is to give
a `sharp' upper bound of the form $r_0\le\ceil{\frac{m-k}{\omega+1}}$,
where $k$ depends on $\omega$ but not $m$.

Our main theorem is below.

\begin{theorem}\label{T:main}
  Suppose $1<\omega<\infty$ and let
  $k(\omega)\coloneq\ceil{\omega-2-\frac{2}{\omega-1}}\in\Z$. The
  maximizing input $r_0(\omega,m)$ for the function
  $g_{\omega,m}(r)=\omega^{-r}\sum_{i=0}^r\binom{m}{i}$
  defined by~\eqref{D:r0} satisfies
  \[
  \Floor{\frac{m+2}{\omega+1}}\le r_0(\omega,m)
  \le\Ceil{\frac{m-k(\omega)}{\omega+1}}.
  \]
\end{theorem}

Theorem~\ref{T:main} implies that $r_0(\omega,m)\in\{r',r'+1\}$
for $\omega>\sqrt{3}$ where $r'=\floor{\frac{m+2}{\omega+1}}$
by Corollary~\ref{C:root3}.
By definition, $r_0(\omega,m)\le m$ so
$r_0(\omega,m)\le\min\{m,\ceil{\frac{m-k(\omega)}{\omega+1}}\}$,~\emph{c.f.}~Lemma~\ref{L:tiny}.

To emphasize that the `ceiling upper bound'
$r_0(\omega,m)\le\ceil{\frac{m-k(\omega)}{\omega+1}}$ is sharp,
we note that the slightly stronger `floor upper bound'
$r_0(\omega,m)\le\floor{\frac{m-k(\omega)}{\omega+1}}$
has infinitely many exceptions. For example, if $\omega=2$,
$m\equiv0\pmod 3$ with $m>12$, then $r_0=\floor{\frac{m}{3}}+1$
by~\cite[Theorem~1]{GP1} and
$\floor{\frac{m-k(\omega)}{\omega+1}}=\floor{\frac{m+2}{3}}=\floor{\frac{m}{3}}<r_0$.

  Unimodal (indeed log-concave) functions different to
  $\omega^{-r}\sum_{i=0}^r\binom{m}{i}$ have been
  considered in~\cite{BP,BP2}. The maximizing input for the
  unimodal function $(1+a)^{-r}\sum_{i=0}^r\binom{m}{i}a^i$ is determined
  in~\cite[Theorem~1.1(b)]{BP} when $a$ is a positive integer, and the
  maximizing input for the unimodal function 
  $\binom{2r}{r}^{-1}\sum_{i=0}^r\binom{m}{i}^2$ is shown to be
  $r=\floor{\frac{m+2}{3}}$ in~\cite[Theorem~1.2]{BP2}.

  This paper is structured as follows. In Section~\ref{S:Prelim} the
  lower bound $\floor{\frac{m+2}{\omega+1}}\le r_0(\omega,m)$ is proved,
  and a strategy is given for establishing upper and lower bounds
  for $r_0(\omega,m)$.
  The approximations~\eqref{E:H} play a key role for this task.
  Section~\ref{S:Partn} considers the set of $\omega$ satisfying
  $k(\omega)=k$ where $k$ is a fixed integer: such $\omega$ lie in a half-open
  interval $I_k=(\omega_k,\omega_{k+1}]$. (The function $M_2(\omega)$
  in the proof of Theorem~\ref{T:main} has discontinuities at the $\omega_k$.)
  Theorem~\ref{T:main} is proved
  in Section~\ref{S:ProofMain} for $\omega>\omega_1=3$
  using an $\cH_1$-approximation, and in Section~\ref{S:wle3}
  for $1<\omega\le3$ via a different method. Section~\ref{S:formula}
  considers when formulas exist for~$r_0(\omega,m)$.

  Bounds for $s_m(r)$ can be obtained by applying various probabilistic bounds
  to the binomial distribution (with $p=1/2$). The
  Berry-Esseen inequality (see~\cite[Remark~5.3]{GP2}) gives an
  approximation involving the error function which requires numerical
  approximation and is unhelpful for Theorem~\ref{T:main}. Similarly,
  the Chernoff bound~\cite[Corollary~4.2]{Worsch} leads to an upper
  bound for $s_m(r)$ involving an exponential function. For our proof
  we use approximations of $\binom{m}{r}/s_m(r)$ involving simple
  rational functions of~$m$ and~$r$.

\section{Preliminaries}\label{S:Prelim}

We shall call $r_0=r_0(\omega,m)$ \textbf{\textit{the}} \emph{maximizing input}
for $g_m(r)$ even though $r_0-1$ is also maximizing in the case
that $g_m(r_0-1)=g_m(r_0)$. The following conditions are equivalent:
\begin{align}
  &r\le r_0\IFF g_m(r-1)\le g_m(r)\IFF \omega s_m(r-1)\le s_m(r)\IFF (\omega-1)s_m(r-1)\le\binom{m}{r},\label{E:ler0}\\
  &r\ge r_0\IFF g_m(r)> g_m(r+1)\IFF \omega s_m(r)> s_m(r+1)\IFF (\omega-1)s_m(r)>\binom{m}{r+1}.\label{E:ger0}
\end{align}
Hence~\eqref{E:ler0} says $r\le r_0\IFF h_m(r)\ge\omega-1$, and~\eqref{E:ger0}
says $r\ge r_0\IFF h_m(r+1)<\omega-1$. Thus $r_0=r_0(\omega,m)$ is
the point the function $h_m(r)$ crosses from above $\omega-1$ to below.

The equivalences~\eqref{E:ler0} and~\eqref{E:ger0} have consequence that
we will use repeatedly.

\begin{lemma}\label{L:r0}
  Let $h_m(r)=\binom{m}{r}/s_m(r-1)$ for $r\in\{1,\dots,m\}$ where
  $s_m(r-1)=\sum_{i=0}^{r-1}\binom{m}{i}$.
  \begin{enumerate}[{\rm (a)}]
  \item Then $m=h_m(1)>h_m(2)>\cdots>h_m(m)=\frac{1}{2^m-1}$ holds, that is $h_m(r)$ decreases.
  \item The condition $0<r\le r_0$ is equivalent to $h_m(r)\ge\omega-1$.
  \item The condition $r\ge r_0$ is equivalent to $h_m(r+1)<\omega-1$.
  \item If $1<\omega_1<\omega_2$, then $r_0(\omega_1,m)\ge r_0(\omega_2,m)$
    for all $m\ge0$.
  \item The lower bound $\floor{\frac{m+2}{\omega+1}}\le r_0(\omega,m)$ is
    true for all $\omega>1$ and $m\ge0$.
  \end{enumerate}
\end{lemma}

\begin{proof}
  First, consider part~(a). To show that $h_m(r)=\binom{m}{r}/s_m(r-1)$ is
  a decreasing function of~$r$, it suffices to show that $1/h_m(r)$ is
  an increasing function.  However,
  \[
  \frac{1}{h_m(r)}=\frac{s_m(r-1)}{\binom{m}{r}}
  =\frac{\binom{m}{r-1}}{\binom{m}{r}}+\cdots+\frac{\binom{m}{1}}{\binom{m}{r}}+\frac{\binom{m}{0}}{\binom{m}{r}}.
  \]
  It suffices to prove that each summand is an increasing function of~$r$.
  Note that
  \begin{equation}\label{E:BinApprox}
   \frac{\binom{m}{r-i}}{\binom{m}{r}}
   =\prod_{j=1}^i\frac{r+1-j}{m-r+j}
  \end{equation}
  is an increasing function of $r$ as each of its factors are increasing.
  This proves part~(a).

  Parts~(b) and~(c) follow from~\eqref{E:ler0},~\eqref{E:ger0} and the
  definition of $h_m(r)=\binom{m}{r}/s_m(r-1)$. For part~(d), the
  definition~\eqref{D:r0} of $r_0(\omega_1,m)$ and the chain
  $h_m(r_0(\omega_1,m)+1)<\omega_1-1<\omega_2-1$ imply
  $r_0(\omega_1,m)\ge r_0(\omega_2,m)$ by part~(c). Part~(e) follows
  from~\cite[Proposition~2.3]{GP2}. However, we give a proof that provides a
  model for the proof of Theorem~\ref{T:main}, but with bounds reversed.
  Let $r'=\floor{\frac{m+2}{\omega+1}}$.
  The bound is clear if $r'=0$. Suppose $r'>0$.
  Now
  $r'\le\frac{m+2}{\omega+1}<\frac{m+2}{2}$ since $\omega>1$, and hence
  the bound
  $\frac{m-2r'}{r'+1}=\frac{a_0+\cH_0}{r'+1}\le h_m(r'+1)$ holds
  by~\cite[Corollary~2.4]{GP2}.
  Replacing $r'$ with $r'-1$ shows $\frac{m-2r'+2}{r'}\le h_m(r')$.
  Furthermore, $r'\le\frac{m+2}{\omega+1}$ implies that
  $\omega-1\le\frac{m-2r'+2}{r'}$. Combining this with
  $\frac{m-2r'+2}{r'}\le h_m(r')$ gives $\omega-1\le h_m(r')$.
  Part~(b) now shows that $\floor{\frac{m+2}{\omega+1}}\le r_0(\omega,m)$.
  This proves part~(e).
\end{proof}

\begin{lemma}\label{L:GP}
  If $0\le r\le\floor{\frac{m}{2}}$, then
  $\frac{m-2r+1}{m-r+1}\le\binom{m}{r}/s_m(r)$.
\end{lemma}

\begin{proof}
  Suppose that $0\le r\le\floor{\frac{m}{2}}$.  Then $0\le r<\frac{m+1}{2}$
  and hence $m-2r+1>0$. Thus $m-r+1>r\ge0$ and $0\le\frac{r}{m-r+1}<1$.
  We shall prove the
  inverted inequality $s_m(r)/\binom{m}{r}\le\frac{m-r+1}{m-2r+1}$.
  Towards this end,
  write $s_m(r)=\sum_{i=0}^rc_i$ where $c_i=\binom{m}{i}$. We want to estimate
  $\frac{s_m(r)}{c_r}=\sum_{i=0}^r\frac{c_i}{c_r}$.
  Let $x_j=\frac{c_{r-j}}{c_{r-j+1}}=\frac{r+1-j}{m-r+j}$ where $1\le j\le r$.
  Then $0<x_r<\cdots<x_2<x_1$. Hence $0\le x_1<1$ and
  $c_{r-j}/c_{r}=x_j\cdots x_2x_1\le x_1^j$. Therefore
  \begin{equation}\label{E:ratio}
  \frac{s_m(r)}{c_r}=
  1+x_1+x_1x_2+\cdots+x_1x_2\cdots x_r
  \le 1+x_1+(x_1)^2+\cdots+(x_1)^r\le\frac{1}{1-x_1}.
  \end{equation}
  Substituting $x_1=\frac{r}{m-r+1}$ shows that
  $\frac{s_m(r)}{c_r}\le\frac{m-r+1}{m-2r+1}$, as claimed.
\end{proof}

The maximizing input $r_0(\omega,m)$ turns out to be less than
$m/2$ plus a constant $C(\omega)$ independent of $m$.
It appears from graphs of $y=g_{\omega,m}(r)$ that $C(\omega)\to\infty$
as $\omega\to1^{+}$.

\begin{lemma}\label{L:m/2}
  Suppose $\omega>1$ and $m\ge2$. Then
  $r_0(\omega,m)\le\floor{\frac{m}{2}}+\ceil{\frac{1}{\omega-1}}-1$.
\end{lemma}

\begin{proof}
  Let $r'=\floor{\frac{m}{2}}+\ceil{\frac{1}{\omega-1}}-1$. The bound holds
  trivially if $r'\ge m$. Suppose $r'<m$. By Lemma~\ref{L:r0}(c) we must prove
  that $h_m(r'+1)<\omega-1$. As $i$ increases from
  $\floor{\frac{m}{2}}$ to $r'+1$, the values of $\binom{m}{i}$
  are non-increasing. Therefore
  \begin{align*}
  s_m(r')\ge\sum_{i=\floor{\frac{m}{2}}}^{r'}\binom{m}{i}
  &\ge\left(r'-\Floor{\frac{m}{2}}+1\right)\binom{m}{r'}
  \ge\left(r'-\Floor{\frac{m}{2}}+1\right)\binom{m}{r'+1}\\
  &=\left(\Ceil{\frac{1}{\omega-1}}-1+1\right)\binom{m}{r'+1}
  \ge\left(\frac{1}{\omega-1}\right)\binom{m}{r'+1}.
  \end{align*}
  Hence $(\omega-1)s_m(r')\ge\binom{m}{r'+1}$, but we want a strict inequality.
  The display proves this if $\binom{m}{r'}>\binom{m}{r'+1}$. If
  $\binom{m}{r'}\le\binom{m}{r'+1}$, then
  $\binom{m}{r'}=\binom{m}{r'+1}$, $r'=\floor{\frac{m}{2}}$ and $m$ is odd.
  In this case, the first displayed line is strict unless $r'=0$,
  that is $m=1$. However, $m\ge2$, so the claim follows since
  \[
  h_m(r'+1)=\frac{\binom{m}{r'+1}}{s_m(r')}<\frac{(\omega-1)s_m(r')}{s_m(r')}
  =\omega-1.\qedhere
  \]
\end{proof}

\section{Partitioning the possible values of \texorpdfstring{$\omega$}{}}
\label{S:Partn}

The author guessed that for each integer $k\in\Z$, the upper bound
$r_0(\omega,m)\le\ceil{\frac{m-k}{\omega+1}}$ would hold for all $\omega$
in a half-open interval $I_k$, say $(\omega_{k},\omega_{k+1}]$. Using an
efficient program~\cite{MyCode} for computing $r_0(\omega,m)$ one can compute
accurate rational approximations to $\omega_k$ for $k\in\{-5,\dots,5\}$.
These data suggested that the $\omega_k$ are roots of a quadratic over~$\Z$.
This happens to be the case (Lemma~\ref{L:k}), and it shaped the statement
of our main theorem.

\begin{figure}[!ht]
\begin{center}
  \begin{tikzpicture}[scale=2] %
  \draw (1,0) circle [radius=0.05];
  \node [above] at (1,0) {$1$};\node [right] at (5.9,0) {$\omega$};
  \draw [->] [thick] (1.05,0)-- (5.8,0);
  \draw [thin] (1.124,0)--(1.124,0.07);
  \draw [thin] (1.132,0)--(1.132,0.07);
  \draw [thin] (1.141,0)--(1.141,0.07);
  \draw [thin] (1.152,0)--(1.152,0.07);
  \draw [thin] (1.164,0)--(1.164,0.07);
  \draw [thin] (1.179,0)--(1.179,0.07);
  \draw [thin] (1.196,0)--(1.196,0.07);
  \draw [thin] (1.217,0)--(1.217,0.07);
  \draw [thin] (1.243,0)--(1.243,0.07);
  \draw [thin] (1.275,0)--(1.275,0.07);
  \draw [thin] (1.317,0)--(1.317,0.07);\draw [thin] (1.372,0)--(1.372,0.07);
  \draw [thin] (1.449,0)--(1.449,0.07);\draw [thin] (1.562,0)--(1.562,0.07);
  \draw [thin] (1.732,0)--(1.732,0.07);\draw [thin] (2,0)--(2,0.07);
  \draw [thin] (2.414,0)--(2.414,0.07);\draw [thin] (3,0)--(3,0.07);
  \draw [thin] (3.732,0)--(3.732,0.07);\draw [thin] (4.562,0)--(4.562,0.07);
  \draw [thin] (5.450,0)--(5.450,0.07);
  \coordinate (w6) at (1.317,0);  \coordinate (w5) at (1.372,0);
  \coordinate (w4) at (1.449,0);  \coordinate (w3) at (1.562,0);
  \coordinate (w2) at (1.732,0);  \coordinate (w1) at (2.000,0);
  \coordinate (w0) at (2.414,0);
  \coordinate (W1) at (3.000,0);
  \coordinate (W2) at (3.732,0);
  \coordinate (W3) at (4.562,0);
  \coordinate (W4) at (5.450,0);
  \coordinate (W5) at (6.372,0);
  \draw (1.372,-0.08) circle [radius=0.03];
  \fill (1.449,-0.08) circle [radius=0.03];\draw (1.402,-0.08)--(1.449,-0.08);
  \draw (1.449,-0.16) circle [radius=0.03];
  \fill (1.562,-0.16) circle [radius=0.03];\draw (1.479,-0.16)--(1.562,-0.16);
  \draw (1.562,-0.08) circle [radius=0.03];
  \fill (1.732,-0.08) circle [radius=0.03];\draw (1.592,-0.08)--(1.732,-0.08);
  \draw (1.732,-0.16) circle [radius=0.03];
  \fill (2.000,-0.16) circle [radius=0.03];\draw (1.762,-0.16)--(2.000,-0.16);
  \draw (2.000,-0.08) circle [radius=0.03];
  \fill (2.414,-0.08) circle [radius=0.03];\draw (2.030,-0.08)--(2.414,-0.08);
  \draw (2.414,-0.16) circle [radius=0.03];
  \fill (3.000,-0.16) circle [radius=0.03];\draw (2.444,-0.16)--(3.000,-0.16);
  \draw (3.000,-0.08) circle [radius=0.03];
  \fill (3.732,-0.08) circle [radius=0.03];\draw (3.030,-0.08)--(3.732,-0.08);
  \draw (3.732,-0.16) circle [radius=0.03];
  \fill (4.562,-0.16) circle [radius=0.03];\draw (3.762,-0.16)--(4.562,-0.16);
  \draw (4.562,-0.08) circle [radius=0.03];
  \fill (5.450,-0.08) circle [radius=0.03];\draw (4.592,-0.08)--(5.450,-0.08);
  \draw (5.450,-0.16) circle [radius=0.03];\draw (5.480,-0.16)--(5.75,-0.16);
  \node [above] at (w2) {$\omega_{-2}\;$};
  \node [above] at (w1) {$\;\omega_{-1}$};
  \node [above] at (w0) {$\omega_{0}$};
  \node [above] at (W1) {$\omega_{1}$};
  \node [above] at (W2) {$\omega_{2}$};
  \node [above] at (W3) {$\omega_{3}$};
  \node [above] at (W4) {$\omega_{4}$};
\end{tikzpicture}
\vskip-2mm
\caption{The partition $\bigcup_{k\in\Z}(\omega_{k},\omega_{k+1}]$ of the interval $(1,\infty)$ where $\omega_k=1+\frac{k+\sqrt{k^2+8}}{2}$}
\label{F:1}
\end{center}
\end{figure}
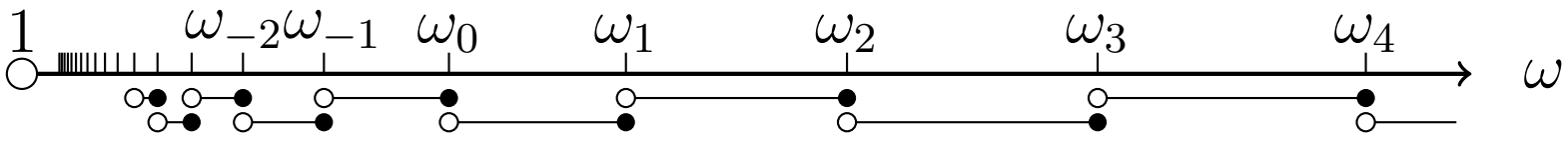

\renewcommand{\arraystretch}{1.2}
\def\CD{\cdot\kern-1pt\cdot\kern-1pt\cdot}
\def\Plus{\kern-1.5pt+\kern-1.5pt}
\begin{table}[!ht]
  \centering
  \begin{tabular}{cccccccccccc}
  \hline
  $k$&$\CD$&$-4$&$-3$&$-2$&$-1$&$0$&$1$&$2$&$3$&$4$&$\CD$\\
  $\omega_k$&$\CD$&$-1\Plus\sqrt{6}$&$\frac{-1+\sqrt{17}}{2}$&$\sqrt{3}$&$2$&$1\Plus\sqrt{2}$&$3$&$2\Plus\sqrt{3}$&$\frac{5+\sqrt{17}}{2}$&$3\Plus\sqrt{6}$&$\CD$\\
  $\approx$&$\CD$&1.45&1.56&1.73&2&2.41&3&3.73&4.56&5.45&$\CD$\\
  \hline
  \end{tabular}
  \caption{Exact and approximate values of $\omega_k=1+\frac{k+\sqrt{k^2+8}}{2}$}\label{T:values}
\end{table}

\begin{lemma}\label{L:m0}
  Suppose $k\in\Z$ and $\omega_{k}=1+\frac{k+\sqrt{k^2+8}}{2}$.
  \begin{enumerate}[{\rm (a)}]
  \item The following estimates show that
    $\displaystyle\lim_{k\to\infty}\omega_k-(k+1)=\lim_{k\to-\infty}\omega_k-1=0$,
    precisely
    \[
    \frac{2}{k}-\frac{4}{k^3}<\omega_{k}-(k+1)<\frac{2}{k}
    \quad\textup{for $k>0$, and}
    \quad-\frac{2}{k}+\frac{4}{k^3}<\omega_{k}-1<-\frac{2}{k}\ \textup{for $k<0$.}
    \]
  \item The condition $\frac{m-k}{\omega+1}+1<\frac{m+3}{2}$ is equivalent to
      $-\frac{2(k+1)}{\omega-1}-1< m$.
  \end{enumerate}
\end{lemma}

\begin{proof}
  (a)~Suppose that $k<0$. Then $x=\frac{8}{k^2}$ satisfies $0<x\le8$. Since
  $1+\frac{x}{2}-\frac{x^2}{8}<\sqrt{1+x}<1+\frac{x}{2}$, we have
  $1+\frac{4}{k^2}-\frac{8}{k^4}<\sqrt{1+\frac{8}{k^2}}<1+\frac{4}{k^2}$.
  Multiplying by $-k>0$ and noting that $\sqrt{k^2+8}=-k\sqrt{1+x}$ gives
  $-k-\frac{4}{k}+\frac{8}{k^3}<\sqrt{k^2+8}<-k-\frac{4}{k}$.
  Rearranging shows that
  $-\frac{2}{k}+\frac{4}{k^3}<\omega_{k}-1<-\frac{2}{k}$ for $k<0$ as claimed.
  The estimates for $\omega_{k}$ with $k>0$ are obtained for the estimates for
  $\omega_{-k}$ using the identity $\omega_{k}-(k+1)=\omega_{-k}-1$.

  (b)~The following are equivalent:
  \[
  \frac{m-k}{\omega+1}+1<\frac{m+3}{2}
  \iff \frac{m-k}{\omega+1}<\frac{m+1}{2}
  \iff 2(m-k)<(\omega+1)(m+1).
  \]
  The final inequality says $-2k-\omega-1<(\omega-1)m$,
  that is $M_1(\omega)\coloneq-\frac{2(k+1)}{\omega-1}-1< m$.
\end{proof}

\begin{lemma}\label{L:k}
  Let $k(\omega)=\ceil{\omega-2-\frac{2}{\omega-1}}$. Then 
  $\omega_{k}<\omega\le\omega_{k+1}$ if and only if $k=k(\omega)$.  
\end{lemma}

\begin{proof}
  Recall that $k=k(\omega)\in\Z$. The following are equivalent
  \begin{align*}
  \omega_k<\omega&\iff 2+k+\sqrt{k^2+8}<2\omega\iff \sqrt{k^2+8}<-k+2(\omega-1)\\
  &\iff k^2+8<k^2-4(\omega-1)k+4(\omega-1)^2\iff (\omega-1)k<(\omega-1)^2-2.
  \end{align*}
  The latter is equivalent to $k<\omega-1-\frac{2}{\omega-1}$.
  Replacing $k$ with $k+1$ shows that $\omega_{k+1}<\omega$ is equivalent to
  $k<\omega-2-\frac{2}{\omega-1}$. Hence $\omega\le\omega_{k+1}$ is equivalent to
  $\omega-2-\frac{2}{\omega-1}\le k$. In summary,
  $\omega_{k}<\omega\le\omega_{k+1}$ means
  $\omega-2-\frac{2}{\omega-1}\le k<\omega-1-\frac{2}{\omega-1}$,
  which, in turn, says that
  $k=\ceil{\omega-2-\frac{2}{\omega-1}}$, as claimed.
\end{proof}

\begin{lemma}\label{L:tiny}
  The upper bound $r_0(\omega,m)\le\ceil{\frac{m-k(\omega)}{\omega+1}}$
  is true if $1<\omega\le\omega_{-m+1}$ for $m\ge0$.
\end{lemma}

\begin{proof}
  It follows from the definition~\eqref{D:r0} that $r_0(\omega,m)\le m$.
  Thus it suffices to prove that $m\le\ceil{\frac{m-k(\omega)}{\omega+1}}$.
  The condition $\omega\le\omega_{-m+1}$
  says that $k(\omega)\le -m$ by Lemma~\ref{L:k}. In particular,
  $k(\omega)\le0$ and $\omega\le\omega_{1}=3$.  Therefore
  $\frac{m-k(\omega)}{\omega+1}\ge\frac{m+m}{\omega+1}$. Certainly
  $\ceil{\frac{2m}{\omega+1}}=m$ is true for $m=0,1$. Assume now that
  $m\ge2$. Then $-m+1<0$ and consequently,
  $\omega_{-m+1}-1<\frac{-2}{-m+1}=\frac{2}{m-1}$ by Lemma~\ref{L:m0}(a).
  Therefore
  \[
  \frac{2m}{\omega+1}\ge\frac{2m}{\omega_{-m+1}+1}
  >\frac{2m}{1+\frac{2}{m-1}+1}=\frac{m}{1+\frac{1}{m-1}}=m-1.
  \]
  Hence $\ceil{\frac{2m}{\omega+1}}\ge m$ and
  $\ceil{\frac{m-k(\omega)}{\omega+1}}\ge\ceil{\frac{2m}{\omega+1}}\ge m\ge
  r_0(\omega,m)$ as claimed.
\end{proof}

\section{Proof of Theorem~\ref{T:main} for \texorpdfstring{$\omega>3$}{}}
\label{S:ProofMain}

In this section we prove Theorem~\ref{T:main} for $\omega>3$ using two
auxiliary functions $M_1(\omega)$ and $M_2(\omega)$.
This is the difficult
case because $\ceil{x}-\floor{y}\le1$ where $x=\frac{m-k}{\omega+1}$ and
$y=\frac{m+2}{\omega+1}$. (To see this, $x\le y$ holds for $k\ge-2$
and $\ceil{x}<x+1\le y+1<\floor{y}+2$, so $\ceil{x}-\floor{y}\le1$.)
The case $1<\omega\le3$ turns out to be easier to prove,
although Theorem~\ref{T:intervals} suggests otherwise.

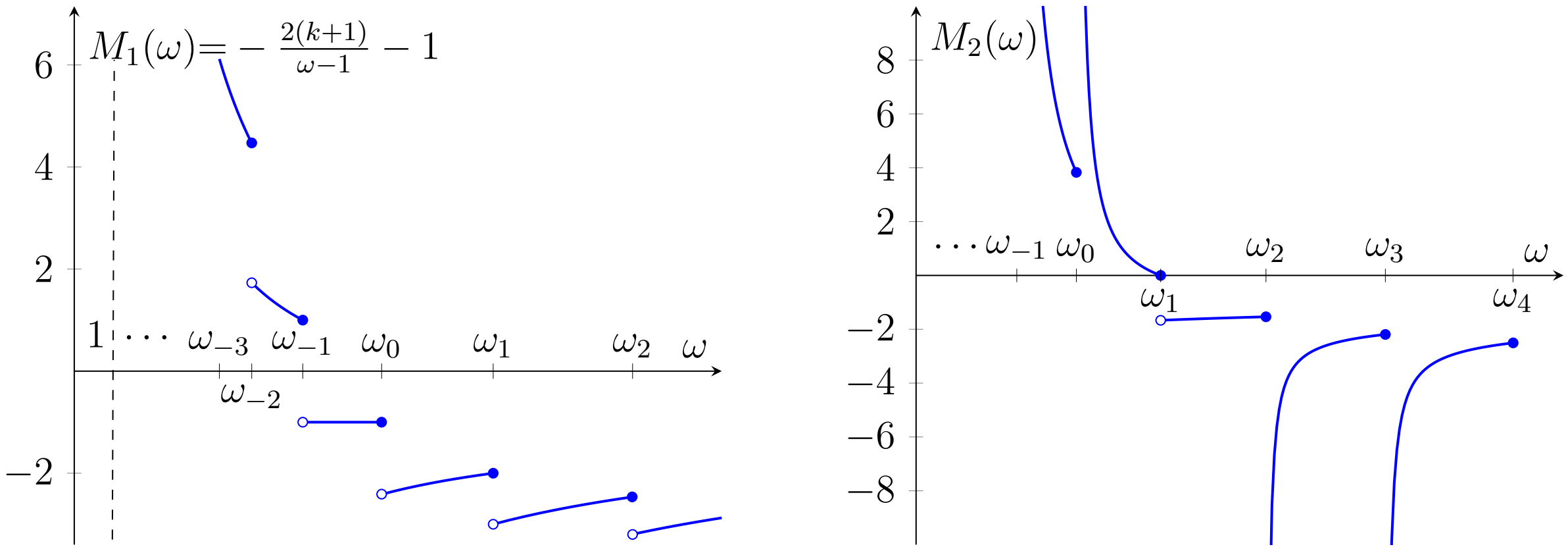
\begin{figure}[!ht]
\begin{center}
\pgfplotsset{compat=1.18} 
\begin{tikzpicture}[scale=0.95,
    declare function = {
      ceiling(\x)=-floor(-\x);
      k(\x)=ceiling(\x-2-2/(\x-1));
      M1(\x)=-2*(k(\x)+1)/(\x-1)-1;}]
   \begin{axis}[
        axis lines = middle, 
        xlabel = $\omega$, ylabel = $M_1(\omega){=}-\frac{2(k+1)}{\omega-1}-1$,
        domain = 0.95:3.73, samples = 10,
        xmin = 0.8, xmax = 4.2, ymin = -3.4, ymax = 7.15,
        xtick = \empty,
        ytick={-2,2,4,6},
    ]
    \addplot[blue,thick,domain=1.562:1.732] {M1(x)};
    \addplot[blue,thick,domain=1.733:1.999] {M1(x)};
    \addplot[blue, thick, domain=2.001:2.414] {M1(x)};
    \addplot[blue, thick, domain=2.415:2.99] {M1(x)};
    \addplot[blue, thick, domain=3.001:3.731] {M1(x)};
    \addplot[blue, thick, domain=3.733:4.2] {M1(x)};
  \node[circle,draw,blue,fill=white,inner sep=1pt] at (axis cs:1.732,1.732) {};
  \node[circle,draw,blue,fill=white,inner sep=1pt] at (axis cs:2,-1) {};
  \node[circle,draw,blue,fill=white,inner sep=1pt] at (axis cs:2.4142,-2.41) {};
  \node[circle,draw,blue,fill=white,inner sep=1pt] at (axis cs:3,-3) {};
  \node[circle,draw,blue,fill=white,inner sep=1pt] at (axis cs:3.732,-3.2) {};
  \node[circle,draw,blue,fill=white,inner sep=1pt] at (axis cs:4.561,-3.25) {};
  \node[circle,draw,blue,fill=blue,inner sep=1pt] at (axis cs:1.732,4.472) {};
  \node[circle,draw,blue,fill=blue,inner sep=1pt] at (axis cs:2,1) {};
  \node[circle,draw,blue,fill=blue,inner sep=1pt] at (axis cs:2.414,-1) {};
  \node[circle,draw,blue,fill=blue,inner sep=1pt] at (axis cs:3,-2) {};
  \node[circle,draw,blue,fill=blue,inner sep=1pt] at (axis cs:3.73,-2.464) {};

   \node[above] at (axis cs:1.562,0) {$\omega_{-3}$};
   \node[below] at (axis cs:1.732,0) {$\omega_{-2}$};
   \node[above] at (axis cs:2,0) {$\omega_{-1}$};
   \node[above] at (axis cs:2.4142,0) {$\omega_{0}$};
   \node[above] at (axis cs:3,0) {$\omega_{1}$};
   \node[above] at (axis cs:3.732,0) {$\omega_{2}$};
   \draw[black,ultra thin] (axis cs:1.562,-0.15) -- (axis cs:1.562,0.15);
   \draw[black,ultra thin] (axis cs:1.732,-0.15) -- (axis cs:1.732,0.15);
   \draw[black,ultra thin] (axis cs:2,-0.15) -- (axis cs:2,0.15);
   \draw[black,ultra thin] (axis cs:2.4142,-0.15) -- (axis cs:2.4142,0.15);
   \draw[black,ultra thin] (axis cs:3,-0.15) -- (axis cs:3,0.15);
   \draw[black,ultra thin] (axis cs:3.732,-0.15) -- (axis cs:3.732,0.15);
   \draw[black,ultra thin] (axis cs:4.562,-0.15) -- (axis cs:4.562,0.25);
 
   \draw[dashed, thin, black] (axis cs:1,-3.3) -- (axis cs:1.01,6.1);
   \node[above] at (axis cs:1.1,0.2) {$1\;\cdots$};
   \end{axis}
\end{tikzpicture}
\qquad
\pgfplotsset{compat=1.18} 
\begin{tikzpicture}[scale=0.95,
    declare function = {
      ceiling(\x)=-floor(-\x);
      k(\x)=ceiling(\x-2-2/(\x-1));a(\x)=(\x-1)^2-k(\x)*(\x-1)-2;
      M2(\x)=-2*k(\x)/(\x-1)-1+4/(\x-1)^2-2*(\x+1)*(\x-3)/((\x-1)^2*a(\x));
     }]
   \begin{axis}[
        axis lines = middle,
        xlabel = $\omega$, ylabel = $M_2(\omega)$,
        domain = 2.001:5.449, samples = 50, 
        xmin = 1.3, xmax = 5.8, ymin = -10, ymax = 10,
        xtick = \empty,
        ytick={-8,-6,-4,-2,2,4,6,8},
    ]
    
  \addplot[blue, thick, domain=2.002:2.4142]  {M2(x)};
  \addplot[blue, thick, domain=2.42:2.995]  {M2(x)};
  \addplot[blue, thick, domain=3.005:3.73]   {M2(x)};
  \addplot[blue, thick, domain=3.74:4.5615] {M2(x)};
  \addplot[blue, thick, domain=4.57:5.449] {M2(x)};
  \node[circle,draw,blue,fill=blue,inner sep=1pt] at (axis cs:2.414,3.828){};
  \node[circle,draw,blue,fill=blue,inner sep=1pt] at (axis cs:3,0){};
  \node[circle,draw,blue,fill=white,inner sep=1pt] at (axis cs:3,-1.667){};
  \node[circle,draw,blue,fill=blue,inner sep=1pt] at (axis cs:3.732,-1.536){};
  \node[circle,draw,blue,fill=blue,inner sep=1pt] at (axis cs:4.562,-2.192){};
  \node[circle,draw,blue,fill=blue,inner sep=1pt] at (axis cs:5.45,-2.505){};

   \node[above] at (axis cs:2,0) {$\omega_{-1}$};
   \node[above] at (axis cs:2.4142,0) {$\omega_{0}$};
   \node[below] at (axis cs:3,0) {$\omega_{1}$};
   \node[above] at (axis cs:3.732,0) {$\omega_{2}$};
   \node[above] at (axis cs:4.5615,0) {$\omega_{3}$};
   \node[below] at (axis cs:5.449,0) {$\omega_{4}$};
   \node[above] at (axis cs:1.6,0.2) {$\cdots$};
   \draw[black,ultra thin] (axis cs:2,-0.25) -- (axis cs:2,0.25);
   \draw[black,ultra thin] (axis cs:2.4142,-0.25) -- (axis cs:2.4142,0.25);
   \draw[black,ultra thin] (axis cs:3,-0.25) -- (axis cs:3,0.25);
   \draw[black,ultra thin] (axis cs:3.732,-0.25) -- (axis cs:3.732,0.25);
   \draw[black,ultra thin] (axis cs:4.562,-0.25) -- (axis cs:4.562,0.25);
   \draw[black,ultra thin] (axis cs:5.449,-0.25) -- (axis cs:5.449,0.25);

   \end{axis}
\end{tikzpicture}

\end{center}
\caption{Graphs of the functions $y=M_1(\omega)$ and $y=M_2(\omega)$ in Theorem~\ref{T:intervals}}
\label{F:2}
\end{figure}

\begin{theorem}\label{T:intervals}
  Suppose $\omega>3$ and let
  $k(\omega)\coloneq\ceil{\omega-2-\frac{2}{\omega-1}}\in\Z$.
  The maximizing input $r_0(\omega,m)$ for the function
  $g_{\omega,m}(r)=\omega^{-r}\sum_{i=0}^r\binom{m}{i}$
  defined by~\eqref{D:r0} satisfies
  \[
  \Floor{\frac{m+2}{\omega+1}}\le r_0(\omega,m)
  \le\Ceil{\frac{m-k(\omega)}{\omega+1}}.
  \]
  These bounds hold if $1<\omega\le3$ when $m>M_2(\omega)$, for an
  explicit function $M_2(\omega)$.
\end{theorem}

\begin{proof}
  Partition the interval $(1,\infty)$ into half-open
  intervals $I_k=(\omega_k,\omega_{k+1}]$ where $k\in\Z$ as per Figure~\ref{F:1}.
  By Lemma~\ref{L:k}, $\omega$ lies in $I_k$ for a unique $k\in\Z$,
  and by its proof $\omega_k<\omega$ implies
  $A_k(\omega)\coloneq(\omega-1)^2-(\omega-1)k-2$ is positive (although
  $A_k(\omega)\to0$ as $\omega\to\omega_k^+$). Hence the graph of $M_2(\omega)$
  has vertical asymptotes at each $\omega_k\ne\omega_1$, as in Figure~\ref{F:2}.
  Nevertheless the graph is continuous on each $I_k$, and 
  defined for all $\omega>1$ as the denominator is never~0. Our
  proof involves some calculations which can be performed quickly, and
  accurately, by any symbolic algebra system. The author used
  the~{\sc Magma}~\cite{BosmaEtAl} code~\cite{MyCode} for this purpose.
  
  The lower bound $\floor{\frac{m+2}{\omega+1}}\le r_0(\omega,m)$
  holds for $\omega>1$ by Lemma~\ref{L:r0}(e). 
  We now prove the upper bound. If
  $r'\coloneq\ceil{\frac{m-k}{\omega+1}}\ge m$, then
  the bound $r_0(\omega,m)\le r'$ holds automatically. Assume that $r'<m$.
  Our proof has two parts. The first part proves that
  $r_0(\omega,m)\le r'$ holds for all sufficiently large $m$,
  say for all $m> M_0$. Towards this lesser aim, we will
  consider two inequalities, where the first is true for $m> M_1$,
  and the second for $m> M_2$. This will allow us to conclude that
  the upper bound $r_0(\omega,m)\le r'$
  is true for all $m> M_0\coloneq\max\{M_1,M_2\}$. The second part proves
  that $M_0<0$ if $\omega>3$, and $M_0=M_2$ if $1<\omega\le3$.
  Hence $r_0(\omega,m)\le r'$ 
  if $\omega>3$ and $m\ge0$, or if $1<\omega\le3$ and $m>M_2$.
  
  {\bf Part 1.} Recall $r'=\ceil{\frac{m-k}{\omega+1}}$. In order
  to prove, for sufficiently large $m$, that $r_0(\omega,m)\le r'$ holds,
  we must prove $h_m(r'+1)<\omega-1$ by Lemma~\ref{L:r0}(c).
  We bound $r'$ by $r_1\le r'<r_2$ where $r_1=\frac{m-k}{\omega+1}$ and
  $r_2=r_1+1$. The inequality $r_2<\frac{m+3}{2}$ holds
  for $m> M_1\coloneq -\frac{2(k+1)}{\omega-1}-1$ by Lemma~\ref{L:m0}(b).
  Assume $m> M_1$.
  Since $r'<r_2<\frac{m+3}{2}$, we have
  \[
    h_m(r'+1)=\frac{\binom{m}{r'+1}}{s_m(r')}\le\frac{1}{r'+1}\left(m-2r'+\frac{2r'}{m-2r'+3}\right)\qquad\textup{for $m> M_1$}
  \]
  by \cite[Corollary~2.4]{GP2}.
  Our estimates $r_1\le r'<r_2$ for $r'$ imply that
  \begin{align*}
    h_m(r'+1)&<\frac{1}{r_1+1}\left(m-2r_1+\frac{2r_2}{m-2r_2+3}\right)
    =\frac{(m-2r_1)(m-2r_2+3)+2r_2}{(r_1+1)(m-2r_2+3)}.
  \end{align*}
  Substituting $r_1=\frac{m-k}{\omega+1}$ and
  $r_2=r_1+1=\frac{m-k+\omega+1}{\omega+1}$ into 
  $\frac{(m-2r_1)(m-2r_2+3)+2r_2}{(r_1+1)(m-2r_2+3)}<\omega-1$
  using the {\sc Magma}~\cite{BosmaEtAl}
  code~\cite{MyCode} gives the inequality $\frac{N}{D}<\omega-1$ where 
  \begin{align*}
    N\coloneq&\;(\omega+1)^2\left[(m-2r_1)(m-2r_2+3)+2r_2\right]\\
    =&\;(\omega-1)^2m^2+(4(\omega-1)k+(\omega+1)^2)m+2(2k^2+(\omega+1)^2)\\
    D\coloneq&\;(\omega+1)^2(r_1+1)(m-2r_2+3)\\
    =&\;(\omega-1)m^2+((3-\omega)k+\omega^2+\omega)m+(\omega+1-2k)k+(\omega+1)^2.
  \end{align*}
  
  View $N,D$ as quadratics in $m$.  
  The bound $\frac{N}{D}<\omega-1$ is equivalent to
  $(\omega-1)D-N>0$ because $D=(\omega+1)^2(r_1+1)(m-2r_2+3)$
  is positive as $r_2<\frac{m+3}{2}$. Note that $(\omega-1)D-N$
  is linear in $m$ because the $m^2$-terms cancel.
  We used~\cite{MyCode} to factor
  $(\omega-1)D-N$ as $(\omega+1)(A_k(\omega)m-B_k(\omega))$ where
  \[
  A_k(\omega)=(\omega-1)^2-k(\omega-1)-2\quad\textup{and}\quad
  B_k(\omega)=2k^2-(\omega-1)k+4-(\omega-1)^2.
  \]
  Therefore the requirement $\frac{N}{D}<\omega-1$ is the
  same as $A_k(\omega)m-B_k(\omega)>0$ for all $m$
  sufficiently large. Since $\omega>\omega_{k}$ and $A_k(\omega_k)=0$,
  it follows that $A_k(\omega)>0$.
  Therefore $m$ must satisfy $m>M_2(\omega)\coloneq\frac{B_k(\omega)}{A_k(\omega)}$.
  In summary, we have proved that the upper bound
  $r_0(\omega,m)\le\ceil{\frac{m-k}{\omega+1}}$
  holds for $m> M_0\coloneq\max\{M_1,M_2\}$ and $\omega$ in the
  range $\omega_{k}<\omega\le\omega_{k+1}$.
  (Note that the sharper upper bound $\ceil{\frac{m-(k+1)}{\omega+1}}$ holds
  in the case that $\omega>\omega_{k+1}$.)
  This completes the proof of the first part.

  {\bf Part 2.} Suppose $k\in\Z$. Next we consider the signs of $M_1$, $M_2$
  and $M_2-M_1$ for different choices of $\omega$. The proof of Part~1
  gave rise to the formulas
  \[
  M_1=-\frac{2(k+1)}{\omega-1}-1\quad\textup{and}\quad
  M_2=\frac{B_k(\omega)}{A_k(\omega)}=\frac{2k^2-(\omega-1)k+4-(\omega-1)^2}{(\omega-1)^2-k(\omega-1)-2}.
  \]
  Readers content with `proof by picture' can refer to Figure~\ref{F:2}
  and omit proofs of {\bf 2(a,b,c)}.

  \vskip2mm\noindent{\bf 2(a)}
  We prove that $M_1\le-1$ if $\omega>2$. The inequality
  $\omega>2$ is the same as $k\ge-1$ by Table~\ref{T:values}. This implies
  $\frac{2(k+1)}{\omega-1}\ge0$. Hence $M_1=-\frac{2(k+1)}{\omega-1}-1\le-1$
  as claimed.

  \vskip2mm\noindent{\bf 2(b)}
  We prove that $M_2<0$ if $\omega>3$. By Table~\ref{T:values},
  we have $k\ge1$. It suffices to prove that the numerator of $M_2$ is
  negative for $k\ge1$. Recall that $1<\omega_k<\omega\le\omega_{k+1}$ and hence
  \[
    2k^2-(\omega-1)k+4-(\omega-1)^2<2k^2-(\omega_k-1)k+4-(\omega_k-1)^2.
  \]
  Write $\omega_k-1=\frac{k+s}{2}$ where $s=\sqrt{k^2+8}$.
  Since $s^2=k^2+8$, the right side equals
  \begin{align*}
    \frac{1}{4}\left(8k^2-2(k+s)k+16-(k+s)^2\right)=k^2-ks+2.
  \end{align*}
  The following are equivalent
  \[
  k^2-ks+2\le0\iff k^2+2\le ks\iff k^4+4k^2+4\le k^2(k^2+8)\iff 4\le4k^2.
  \]
  The last inequality is true since $k\ge1$.
  Whence $M_2<0$ if $\omega>3$, as claimed.

  \vskip2mm\noindent{\bf 2(c)} We claim that $M_2\ge0$ if $1<\omega\le3$.
  First, the inequality $\omega\le3$ is the same
  as $k\le0$ by Table~\ref{T:values},
  so we must show that the numerator 
  $2k^2-(\omega-1)k+4-(\omega-1)^2$ of $M_2$ is non-negative for $k\le0$.
  Write $\xi=\omega-1$. We must show
  $f(\xi)=2k^2-\xi k+4-\xi^2\ge0$ where $0<\xi\le2$.
  Now $4-\xi^2\ge0$ as $0<\xi\le2$ and
  $2k^2-\xi k\ge0$ as $k\le0$. Hence $f(\xi)\ge0$ and so $M_2\ge0$ as claimed.
  This proves {\bf 2(c)} and concurs with Figure~\ref{F:2}.
  
  \vskip2mm\noindent{\bf 2(d)} We prove that $M_2> M_1$ if $1<\omega\le 3$.
  Using a symbolic algebra system e.g.~\cite{MyCode}~shows
  \begin{align*}
    M_2-M_1&=\frac{-2(\omega+1)k+2\omega^2-2\omega-4}{(\omega-1)A_k(\omega)}
    =\frac{2(\omega+1)(-k+\omega-2)}{(\omega-1)A_k(\omega)}.
  \end{align*}
  Now $(\omega-1)A_k(\omega)>0$
  since $1<\omega_{k}<\omega$, so the sign of $M_2-M_1$ is determined
  by its numerator. The condition $M_2-M_1>0$ is therefore equivalent to
  $\omega-2>k$. However,
  \[
  k=\Ceil{\omega-2-\frac{2}{\omega-1}}\le\Ceil{\omega-2-\frac{2}{3-1}}
  =\Ceil{\omega-3}<\omega-2.
  \]
  Hence $M_2> M_1$ holds for $1<\omega\le3$, as claimed. This proves {\bf 2(d)}.
  
  Set $M_0\coloneq\max\{M_1,M_2\}$. It follows from {\bf 2(a)}  and {\bf 2(b)}
  that  $M_0<0$ for $\omega>3$, and by {\bf 2(c,d)} that $M_0=M_2\ge0$
  if $1<\omega\le3$.  In Part {\bf 1}, we showed that the bounds
  $\floor{\frac{m+2}{\omega+1}}\le r_0(\omega,m)
  \le\ceil{\frac{m-k(\omega)}{\omega+1}}$ hold for all $m> M_0$.
  Since $m$ is a non-negative integer, the bounds hold for all $m\ge0$ when
  $\omega>3$, and for all $m> M_2$ when $1<\omega\le3$. This completes
  the proof of the theorem.
\end{proof}

\begin{remark}\label{R:near1}
  The function $M_2(\omega)$ in Theorem~\ref{T:intervals} grows
  quickly as $\omega\to\omega_k^+$, in particular for $\omega\to1^+$.
  For example, if $\omega=1+\frac{1}{q}$
  where $q$ is a positive integer, then
  $k(\omega)$ equals $\ceil{1+\frac{1}{q}-2-2q}=-2q$ and hence
  $M_2(\omega)=\frac{8q^2+(2q)/q+4-1/q^2}{1/q^2+2-2}=8q^4+6q^2-1$.\qed
\end{remark}

\section{Proof of Theorem~\ref{T:main} for \texorpdfstring{$1<\omega\le3$}{}}
\label{S:wle3}

The continued fraction~\eqref{E:Kop} and the
bounds~\eqref{E:H} (\emph{c.f.}~\cite[Proposition~2.3]{GP2})
give arbitrarily sharp upper and lower bounds for
$\binom{m}{r}/s_m(r)$, for any $r$ with
$0\le r\le\floor{\frac{m}{2}}+1$. While the $\cH_1$-approximation is
easy to manipulate, the $\cH_2, \cH_3, \dots$ approximations
become progressively more cumbersome to handle. In this section, we
give a simple and remarkably accurate approximation to
$\binom{m}{r}/s_m(r)$ in Lemma~\ref{L:main}. The lower bound
$\frac{m-2r+1}{m-r+1}$ is proved in Lemma~\ref{L:GP} for
$r\le\floor{\frac{m}{2}}$ and the slightly larger upper bound
$\frac{m-2r+2-k}{m-r+1-k}$ below holds for $1<\omega\le3$.
Our proof of Theorem~\ref{T:main} for $1<\omega\le3$ uses this
upper bound.

\begin{lemma}\label{L:main}
Suppose $m,r\in\Z$ and $0\le r\le m$.
Let $\omega>1$ and $k$ be real numbers with
\[
  \textup{(H1)}\quad r-1<\frac{m-k}{\omega+1}
  \qquad\text{and}\qquad
  \textup{(H2)}\quad k<\omega-1-\frac{2}{\omega-1}.
\]
Suppose also that $r\ge1$ or $k<m+1$; this holds automatically if $\omega\le3$.
Then
\[
  \frac{\binom{m}{r}}{\sum_{i=0}^{r}\binom{m}{i}}
  \;\le\; \frac{m-2r+2-k}{m-r+1-k}.
\]
\end{lemma}

Before proving Lemma~\ref{L:main}, we prove two lemmas and introduce
some abbreviations. For integers $m,r$ with $0\le r\le m$, write
\[
  c_i=\binom{m}{i},\qquad s(j)=\sum_{i=0}^{j}c_i\quad(s(-1)=0),\qquad
  t(j)=\frac{s(j+1)}{s(j)} .
\]

\begin{lemma}\label{L:tdecreasing}
The sequence $t(0),t(1),\dots,t(m-1)$ is strictly decreasing.
\end{lemma}

\begin{proof}
Since $h_m(r)=\binom{m}{r}/s_m(r-1)$ is a strictly decreasing function of $r$,
see for example Lemma~\ref{L:r0}(a), so too is
$t(r-1)=s(r)/s(r-1)=1+c_r/s(r-1)=1+h_m(r)$.
\end{proof}

\begin{lemma}[An identity]\label{L:identity}
Suppose $1\le r\le m$, $s(j)=\sum_{i=0}^j c_i$ and $c_i=\binom{m}{i}$. Then
\[
  r\,c_{r}=(m-2r+2)\,s(r-1)+2\sum_{j=0}^{r-2}s(j).
\]
\end{lemma}

\begin{proof}
Let $\Delta(r)$ be the left side minus the right side. Then
$\Delta(1)=c_1-m=0$. For $2\le r\le m$, the difference
$\Delta(r)-\Delta(r-1)$ equals
\begin{align*}
  &\hskip 5.7mm r c_{r}-(r-1) c_{r-1}-(m-2r+2)s(r-1)+(m-2r+4)s(r-2)-2s(r-2)\\
  &=r c_{r}-(r-1) c_{r-1}-(m-2r+2)c_{r-1}
   =r c_{r}-(m-r+1)c_{r-1}=0,
\end{align*}
because $r\binom{m}{r}=(m-r+1)\binom{m}{r-1}$.
Hence $\Delta(r)=0$ for $1\le r\le m$, and equality follows.
\end{proof}

\begin{proof}[Proof of Lemma~$\ref{L:main}$]
Write $N=m-2r+2-k$ for the numerator of the right-hand side. The denominator is
$m-r+1-k=N+r-1$. Hypothesis (H1) is equivalent to
\[
  \text{(H1)}\qquad\qquad N>(\omega-1)(r-1).
\]

We first show that $N+r-1>0$. If $r\ge1$, this follows from (H1), since
$N+r-1>\omega(r-1)\ge0$. If $r=0$, then $N+r-1=m+1-k>0$ by the extra
assumption $k<m+1$. (When $\omega\le3$ we have $\omega-1-2/(\omega-1)\le1$,
so $k<1\le m+1$ follows from (H2).)

Since $N+r-1>0$ and $s(r)=s(r-1)+c_r$, the claimed inequality can be written
\begin{align}\label{E:bat}
  \begin{split}
    \frac{c_r}{s(r)}\le\frac{N}{N+r-1}
    &\iff c_r(N+r-1)\le N\bigl(s(r-1)+c_r\bigr)\\ 
    &\iff (r-1)\,c_r\le N\,s(r-1).
  \end{split}
\end{align}
For $r=0$,~\eqref{E:bat} says $-c_0\le0$, which is true.
Assume $r\ge1$, and set
\[
  h=\frac{c_r}{s(r-1)}=t(r-1)-1>0 .
\]
Then~\eqref{E:bat} may be rephrased as $(r-1)h\le N$.

We next use Lemma~\ref{L:identity} to prove $(r-1)h\le N$.
Dividing the identity in Lemma~\ref{L:identity} by $s(r-1)$ and writing
\[
  S\coloneq\sum_{j=0}^{r-2}\frac{s(j)}{s(r-1)}=\sum_{i=1}^{r-1}\frac{s(i-1)}{s(r-1)}
\]
gives $rh=(m-2r+2)+2S$. Consequently,
\[
  (r-1)h=(m-2r+2)+2S-h.
\]
Since $N=(m-2r+2)-k$, the inequality $(r-1)h\le N$ is equivalent to
\begin{equation}\label{E:fox}
  2S-h\le -k.
\end{equation}

The next step is to bound $S$.
If $r=1$ then $S=0$. If $r\ge2$, put $\tau\coloneq t(r-2)$.
Observe that 
$\frac{s(r-1)}{s(i-1)}=\prod_{\ell=1}^{r-i}\frac{s(r-\ell)}{s(r-1-\ell)}
=\prod_{\ell=1}^{r-i}t(r-1-\ell)$ for $1\le i\le r-1$.
By Lemma~\ref{L:tdecreasing}, $t(r-1-\ell)\ge t(r-2)=\tau$ for $1\le \ell\le r-1$, so
\[
  S=\sum_{i=1}^{r-1}\prod_{\ell=1}^{r-i}\frac{1}{t(r-1-\ell)}
  \le\sum_{i=1}^{r-1}\tau^{-(r-i)}<
  \sum_{j=1}^\infty\tau^{-j}=\frac{\tau^{-1}}{1-\tau^{-1}}=\frac{1}{\tau-1}.
\]
Again by Lemma~\ref{L:tdecreasing}, $\tau-1=t(r-2)-1>t(r-1)-1=h$. Hence in all
cases $S< 1/h$, and therefore
\[
  2S-h< \frac{2}{h}-h.
\]
The function $\varphi(x)=\frac{2}{x}-x$ is strictly
decreasing for $x>0$ as $\varphi'(x)=-\frac{2}{x^2}-1<0$.

Consider the following two cases:\newline
{\sc Case 1.} $h\ge \omega-1$. Then
  $2S-h\le\varphi(h)\le\varphi(\omega-1)=\dfrac{2}{\omega-1}-(\omega-1)<-k$
  by (H2). This is inequality~\eqref{E:fox}.
  Hence $(r-1)h\le N$ holds, as shown above.\newline
{\sc Case 2.} If $h<\omega-1$, then $(r-1)h\le(\omega-1)(r-1)<N$
  by (H1).\newline
In either case $(r-1)h\le N$ holds, which is equivalent to the claimed
inequality by~\eqref{E:bat}.
\end{proof}

\begin{remark}
Each hypothesis handles one case: (H1) covers $h<\omega-1$ and (H2) covers
$h\ge \omega-1$. The crossover at $h=\omega-1$ is significant for finding $r_0$
by Lemma~\ref{L:r0}(b,c).\qed
\end{remark}

\begin{theorem}\label{T:I}
  Suppose $1<\omega\le3$ and let
  $k(\omega)\coloneq\ceil{\omega-2-\frac{2}{\omega-1}}\in\Z$. The
  maximizing input $r_0(\omega,m)$ for the function
  $g_{\omega,m}(r)=\omega^{-r}\sum_{i=0}^r\binom{m}{i}$ defined by~\eqref{D:r0}
  satisfies
  \[
  \Floor{\frac{m+2}{\omega+1}}\le r_0(\omega,m)
  \le\Ceil{\frac{m-k(\omega)}{\omega+1}}.
  \]
\end{theorem}

\begin{proof}
  Assume that $1<\omega\le3$.
  Let $r=\ceil{\frac{m-k}{\omega+1}}$ where $k=k(\omega)$.
  We must prove $r_0(\omega,m)\le r$ for $m\ge0$. This is clear if $r\ge m$
  as $r_0(\omega,m)\le m$. Assume henceforth that $r<m$. It follows from
  the definitions
  of $r$ and $k$ that $\frac{m-k}{\omega+1}\le r<\frac{m-k}{\omega+1}+1$
  and $\omega-2-\frac{2}{\omega-1}\le k<\omega-1-\frac{2}{\omega-1}$.
  The bound in Lemma~\ref{L:main} gives
  \[
  h_m(r+1)=\frac{\binom{m}{r+1}}{s_m(r)}
  =\frac{\frac{m-r}{r+1}\binom{m}{r}}{s_m(r)}
  \le\frac{m-r}{r+1}\cdot\frac{m-2r+2-k}{m-r+1-k}.
  \]
  Therefore it suffices, by Lemma~\ref{L:r0}(c), to prove that
  $\frac{(m-r)(m-2r+2-k)}{(r+1)(m-r+1-k)}<\omega-1$.
  The factor $m-r+1-k$ is positive by the proof of Lemma~\ref{L:main}.
  Cross-multiplying gives
  $(m-r)(m-2r+2-k)<(\omega-1)(r+1)(m-r+1-k)$. To avoid the difficulty of the
  ceiling function, we write $r=\frac{m-k}{\omega+1}+\eps$ where $0\le\eps<1$.
  Substituting this value of $r$ into the inequality, multiplying by $\omega+1$
  and rearranging, the desired inequality has the form $am+b>0$.
  Using a computational algebra package (\cite{MyCode} uses~\cite{BosmaEtAl})
  shows that
  \[
  a=(\omega^2+\omega)\eps+(\omega-1)^2-k(\omega-1)-2
  \quad\textup{and}\quad
  b=-(\omega+1)^2\eps^2+\beta_1\eps+\beta_0
  \]
  where $\beta_1=(-\omega^2+\omega+2)k+2(\omega+1)$ and
  $\beta_0=(\omega-1)k^2-(\omega^2+1)k+\omega^2-1$.
  We must show that $am+b>0$
  for all $m\ge0$ and $1<\omega\le3$. It was noted in Lemma~\ref{L:k} that
  $k<\omega-1-\frac{2}{\omega-1}$ and hence $(\omega-1)^2-k(\omega-1)-2>0$.
  It now follows that $a>0$. Therefore, it remains to prove
  that $b>0$. View $b=b(\eps,\omega)$ as a quadratic polynomial in $\eps$
  over $\Z[\omega]$. Since the coefficient of $\eps^2$ is negative,
  and $0\le\eps<1$, proving that $b(\eps,\omega)>0$ is the
  same as showing that $b(0,\omega)>0$ and $b(1,\omega)\ge0$.
  However, $b(0,\omega)=\beta_0>0$ since
  $(\omega-1)k^2\ge0$, $-(\omega^2+1)k\ge0$ and $\omega^2-1>0$.
  Finally, 
  \[
  b(1,\omega)=-(\omega+1)^2+\beta_1+\beta_0
  =(\omega-1)k^2-(2\omega+1)(\omega-1)k.
  \]
  However, $(\omega-1)k^2\ge0$ and $-(2\omega+1)(\omega-1)k\ge0$, as $k\le0$.
  Therefore $b(1,\omega)\ge0$. This completes the proof.
\end{proof}

\begin{proof}[Proof of Theorem~$\ref{T:main}$]
  Theorems~\ref{T:intervals}, \ref{T:I} imply the result
  as $(1,3]\cup(3,\infty)=(1,\infty)$.
\end{proof}

\section{Towards a formula for~\texorpdfstring{$r_0(\omega,m)$}{}}\label{S:formula}

Theorem~\ref{T:main} gives a \emph{range} of integer values for the
maximizing input $r_0(\omega,m)$ for $g_{\omega,m}(r)$. Is there a
\emph{formula}? The remarks below suggest that no
simple formula for $r_0(\omega,m)$ exists for all $\omega$.
However, if $\omega=\frac{p}{q}$ is rational with $p,q\in\Z$, $0<q<p$, then
I claim that there are precise formulas for $r_0(\omega,m)$ depending on
the value of $m\mod(p+q)$ provided $m$ is `large enough'. It would
take us too far afield to prove this claim here.

\begin{lemma}\label{L:root3}
  Let $x,y$ be real with $x\le y$ and $\ceil{x}\ge\floor{y}$.
  Then $\ceil{x}=\floor{y}$ or $\floor{y}+1$.
\end{lemma}

\begin{proof}
  Let $n$ be the number of integers in the closed interval $[x,y]$. We show that
  $n=0,1$. If $n\ge2$, then there exist integers $k_1,k_2$ with
  $x\le k_1<k_2\le y$. Therefore $\ceil{x}\le k_1<k_2\le\floor{y}$, a
  contradiction as $\ceil{x}\ge\floor{y}$. If $n=0$, then there exists
  an integer $k$ with $k<x\le y<k+1$, so $\ceil{x}=k+1$ and $\floor{y}=k$.
  Thus $\ceil{x}=\floor{y}+1$. If $n=1$, then there exists a unique integer~$k$
  with $x\le k\le y$, so $\ceil{x}\le k\le\floor{y}$.
  Hence $\ceil{x}=\floor{y}$.
\end{proof}

Theorem~\ref{T:main} recovers~\cite[Theorem~1.3]{GP2} for $\omega>\sqrt{3}$.

\begin{corollary}\label{C:root3}
  If $\omega>\sqrt{3}$, then $r_0(\omega,m)$ equals $r'$ or $r'+1$
  where $r'=\floor{\frac{m+2}{\omega+1}}$.
\end{corollary}

\begin{proof}
  Let $x=\frac{m-k}{\omega+1}$ and $y=\frac{m+2}{\omega+1}$.
  Since $\omega>\sqrt{3}$, $k\ge-2$, and $x\le y$. By Theorem~\ref{T:main},
  $\floor{y}\le r_0(\omega,m)\le\ceil{x}$, so the result follows from
  Lemma~\ref{L:root3}.
\end{proof}

If $r'\coloneq\floor{\frac{m+2}{\omega+1}}$, the cases $r_0(\omega,m)=r'$
and $r_0(\omega,m)=r'+1$ both occur infinitely often for certain $\omega$.
For example, $r_0(2,m)=\floor{\frac{m}{3}}+1$ holds if $m>12$
by~\cite[Theorem~1]{GP1}. If $m\equiv0\pmod3$, then
$r'=\floor{\frac{m}{3}}$ and $r_0(2,m)=r'+1$, and if $m\not\equiv0\pmod3$, then
$r'=\floor{\frac{m}{3}}+1$ and the other possibility $r_0(2,m)=r'$ occurs.
Also, $r_0(\omega,m)=r'$ if $\omega\ge3$ is an integer and $m\ge0$
by~\cite[Theorem~1.4]{GP2}. 

We claim (without proof) that for $\omega=3/2$ and $m\ge213$, the
function $g_{\omega,m}(r)$ has a unique maximum at
$r_0(\omega,m)=\floor{\frac{2m+11}{5}}$. More generally,
we claim that for $p,q\in\Z$ with $0<q<p$ and $m>m_0$ there exist formulas for
$r_0(p/q,m)$ that depend on $m\mod(p+q)$.

\section*{Acknowledgement}
The author thanks claude.ai for reading an earlier PDF of this paper and finding
multiple mistakes. The mathematical and grammatical errors were easily
corrected and included use of wrong symbols such as
$\floor{\,}, \ceil{\,}, <, \le$. In addition, Lemma~\ref{L:m/2} was
false for $\omega=2$ and  $m = 1$, and the $\omega=2$
residue classes in Section~\ref{S:formula} were swapped.

\end{document}